\documentclass[11pt,a4paper,reqno]{amsart}
\usepackage[margin=20mm]{geometry}
\usepackage{amssymb,microtype,xcolor}
\definecolor{ink}{RGB}{22,64,94}
\usepackage[colorlinks,linkcolor=ink,citecolor=ink,urlcolor=ink,
  pdftitle={The parameters of eggs in finite projective spaces},
  pdfkeywords={egg, translation generalised quadrangle, relative difference set, finite geometry}]{hyperref}

\newcommand{\F}{\mathbb F}
\newcommand{\E}{\mathcal E}
\newcommand{\PG}{\mathrm{PG}}
\newcommand{\doi}[2]{\href{https://doi.org/#1}{#2}}
\newtheorem*{mainthm}{Theorem A}
\newtheorem*{corollary}{Corollary B}
\newtheorem{lemma}{Lemma}[section]
\newtheorem{proposition}[lemma]{Proposition}
\theoremstyle{definition}
\newtheorem*{remark}{Remark}

\renewcommand{\ge}{\geqslant}

\title{The parameters of eggs in finite projective spaces}
\author{John Bamberg}
\address{Department of Mathematics and Statistics, The University of Western Australia,
Perth, W.A., Australia.}

\begin{document}
\begin{abstract}
We prove that an egg in $\PG(2n+m-1,q)$
has $m=n$ or $m=2n$. Consequently, every finite thick translation
generalised quadrangle has order $(s,s)$ or $(s,s^2)$ for some prime-power $s$. 
The main idea is the observation, that for $m>n$, 
an egg gives rise to a relative
difference set of the additive group of a tangent space.
\end{abstract}

\keywords{egg; relative difference set; translation generalised quadrangle}
\subjclass[2020]{51E20; 05B10}

\maketitle

\section{Introduction}

Two objects in finite geometry are equivalent: \emph{eggs} of finite projective spaces and \emph{translation generalised quadrangles}. Let $n,m$ be positive integers and let $q$ be a prime power. An
\emph{egg} $\E$ in $\PG(2n+m-1,q)$ is a set of $q^m+1$ subspaces of
dimension $n-1$ satisfying the following conditions.
\begin{enumerate}
\item[(i)] Any three distinct members of $\E$ span a $(3n-1)$-space.
\item[(ii)] Each $E\in\E$ lies in an $(n+m-1)$-space $T_E$ disjoint
from every other member of $\E$.
\end{enumerate}
We call $T_E$ the \emph{tangent space} at $E$. Eggs with $m=n$ and
$m=2n$ are called \emph{pseudo-ovals} and \emph{pseudo-ovoids},
respectively. Field reduction of an \emph{oval} of $\PG(2,q^n)$ results in a pseudo-oval of
$\PG(3n-1,q)$, whereas field reduction of an \emph{ovoid} of $\PG(3,q^n)$ results in
a pseudo-ovoid of $\PG(4n-1,q)$. Every known egg is either a pseudo-oval or pseudo-ovoid.

Thas \cite{Thas} introduced pseudo-ovals and an early, more restrictive
notion of a \emph{generalised ovoid}, in 1971. The general definition above arose
in the study of translation generalised quadrangles. Payne and Thas
\cite[8.7.1]{PT} showed that an egg gives rise to a translation generalised
quadrangle of order $(q^n,q^m)$ and that every finite thick translation
generalised quadrangle arises in this way. Payne and Thas \cite[8.7.2]{PT} also proved that if $m\ne n$, then
$n=a(m-n)$ for some odd positive integer $a$.
For even $q$ they showed that $a=1$; that is, $m=2n$. 
Rottey and Van de Voorde \cite[Lemma~8]{RV}
proved that $m=2n$ whenever $m>n$ and the egg is
\emph{good at an element}.
Hirschfeld and Thas asked whether any examples with $a>1$ exist
\cite[Section~6.6(a)]{HT15}, \cite[Open Problem~14]{HT25}.
We answer this question in the negative.

\begin{mainthm}
If there is an egg in $\PG(2n+m-1,q)$, then $m=n$ or $m=2n$.
\end{mainthm}

By \cite[8.7.1]{PT} we immediately obtain the following.

\begin{corollary}
If a finite thick translation generalised quadrangle has order $(s,t)$,
then $t=s$ or $t=s^2$.
\end{corollary}

The main observation of this note is that a \emph{relative difference set} arises from an egg 
when $m>n$. So suppose $m>n$, and fix an egg element $E$ and work in the underlying vector
space, thought of as an abelian group. A nonzero coset of $T_E$ meets each of the other egg elements in
one point. These points form a relative difference set with forbidden
subgroup $E$ once we choose an origin in the coset. 

\subsection*{Declaration of AI use:} During the preparation of this work, the author used a large language model 
and it found the central idea of using relative difference sets of direct sums of abelian groups. The author subsequently developed, rigorously verified, and adapted all mathematical arguments and results for a finite geometry audience, and takes full responsibility for the content of the publication.

\section{A restriction on relative difference sets}\label{sec:rds}

Let $E$ be a subgroup of order $s$ and index $t>1$ in a finite
abelian group, written additively. A \emph{relative difference set}
with \emph{forbidden subgroup} $E$ is a subset $D$ whose ordered
differences of distinct elements cover every element outside $E$
equally often and no element of $E$. Thus $D$ meets each coset of $E$
in at most one point. We need the \emph{semiregular} case, when $D$
is a transversal of $E$. Each element outside $E$ then occurs
$t(t-1)/(st-s)=t/s$ times as a difference. In the standard notation,
$D$ is a relative $(t,s,t,t/s)$-difference set (see \cite[Example~1.6]{JedwabLi}).
When the group is $E\oplus L$, the preimages (i.e., fibres) of the projection of $D$
onto $E$ are the intersections of $D$ with the cosets of $L$.
For example, when $s$ is a prime power, the graph of the norm map
\[
 D=\{(z^{s+1},z):z\in\F_{s^2}\}\subseteq \F_s\oplus\F_{s^2}
\]
is an affine model of an elliptic quadric with one point removed.
For $h\ne0$, the difference
\[
 (z+h)^{s+1}-z^{s+1}=\mathrm{Tr}_{s^2/s}(h^s z)+h^{s+1}
\]
takes each value in $\F_s$ exactly $s$ times, since the trace is a nonzero
$\F_s$-linear functional. Thus $D$ is a relative $(s^2,s,s^2,s)$-difference set in $\F_s\oplus\F_{s^2}$
with forbidden subgroup $\F_s\oplus\{0\}$. The norm map has one preimage of size one (containing just zero),
and all other preimages have size $s+1$. The next lemma recovers
this distribution from a divisibility condition.

\begin{lemma}\label{lem:projection}
Let $E$ and $L$ be finite abelian groups of orders $s$ and $t$,
respectively, where $1<s<t$. Let $D$ be a semiregular relative difference set in $E\oplus L$ with
forbidden subgroup $E$. Let $r:=1+t/s$ and $n_y:=|D\cap(L+y)|$ for $y\in E$. If $n_0=1$ and
$r\mid n_y$ for all $y\ne0$, then $t=s^2$ and $n_y=s+1$ for all $y\ne0$.
\end{lemma}

\begin{proof}
First we count ordered pairs of distinct elements of $D$ in the same coset of $L$, in two ways.
Each of the $t-1$ nonzero elements of $L$ occurs $t/s=r-1$ times as a difference, so
\[
 \sum_{y\ne0}n_y(n_y-1)=(t-1)(r-1)=(r-1)\sum_{y\ne0}n_y.
\]
Hence $\sum_{y\ne0}n_y(n_y-r)=0$. 
Since $r\mid n_y$ for $y\ne0$, each such $n_y$ is either
zero or at least $r$. Thus every summand is nonnegative
and so must vanish, giving
\[
n_y\in\{0,r\} \quad\text{for all }y\ne0.
\]

Now fix $0\ne y\in E$ and count ordered pairs $(u,v)\in D\times D$
such that $v-u\in L+y$. Since $(L+y)\cap E=\{y\}$, there are
$t-1$ possible differences, each occurring $r-1$ times.
On the other hand, for each $z\in E$, there are $n_z$ choices
for $u\in D\cap(L+z)$, and hence $n_{z+y}$ choices for
$v\in D\cap(L+z+y)$. Thus
\begin{equation}\label{eq:opposite}
 (r-1)(t-1)=\sum_{z\in E} n_z n_{z+y}
 \equiv n_y+n_{-y}\pmod{r^2},
\end{equation}
where the congruence follows from $n_0=1$ and the divisibility
of $n_z$ by $r$ for every nonzero $z\in E$.
As $r>2$, the three possible values $0,r,2r$ are distinct
modulo $r^2$. Thus $n_y+n_{-y}$ is constant for $y\ne0$. Since $t>s$, its average satisfies
\[
 \frac{2(t-1)}{s-1}>\frac{2t}{s}=2(r-1)>r.
\]
It follows that $n_y+n_{-y}=2r$, so $n_y=r$ for every $y\ne0$.
Now $s(r-1)=t=1+(s-1)r$ gives $r=s+1$ and $t=s^2$.
\end{proof}

\section{A relative difference set arising from an egg}\label{sec:affine}

Return to the egg $\E$ and work in $V=\F_q^{\,2n+m}$. Any three egg
elements are independent, so $m\ge n$. Suppose $m>n$ and let
$s:=q^n$, $t:=q^m$ and $r:=1+t/s=1+q^{m-n}$. Since $m=(a+1)(m-n)$
with $a$ odd, we have $t=(r-1)^{a+1}\equiv1\pmod r$.
By Payne and Thas \cite[8.7.2]{PT}, as restated in \cite[Theorem~1.3]{LP},
each point outside the egg elements lies in zero or $r$ tangent spaces,
and the annihilators of the tangent spaces form an egg in $\PG(V^*)$.
Thus three distinct tangent spaces have intersection of codimension
$3n$. The natural map from $V$ to the direct sum of the three quotients
is therefore onto, so arbitrary translates of these spaces meet in
$q^{m-n}=r-1$ vectors.

For eggs of $\mathrm{PG}(4n-1,q)$, the point set $D$ below
has previously been considered by Monzillo, Penttila and
Siciliano~\cite[Section~3]{MPS} in connection with the
construction of unitals in translation planes.
Here we show that, more generally, $D$ gives rise to a
semiregular relative difference set.
Fix $E\in\E$ and a nonzero coset $A$ of $T_E$. For each $F\ne E$,
we have $V=T_E\oplus F$, so $A$ meets $F$ in a single point.
Let $D$ be the set of these $t$ points:
\[
D=\bigcup_{F\in\E\setminus\{E\}}(F\cap A).
\]
No two differ by an element
of $E$, since any three egg elements are independent. Moreover,
$D\cap T_F=A\cap F$ for each $F\ne E$.

\begin{proposition}\label{prop:section}
Any translation taking $A$ onto $T_E$ takes $D$ to a relative
$(t,s,t,r-1)$-difference set in $T_E$ with forbidden subgroup $E$.
For each $F\ne E$, every nonzero coset of $T_F$ meets $D$ in a
multiple of $r$ points.
\end{proposition}

\begin{proof}
We count incidences with the tangent spaces modulo $r$. Each point
of $D$ contributes one, while each point of $A\setminus D$ contributes
zero since it lies in zero or $r$ tangent spaces.

Fix $F\ne E$ and take $v\in V\setminus T_F$. The set $A\cap(T_F+v)$ misses
$T_E$ and $T_F$ and meets each of the remaining $t-1$ tangent spaces
in $r-1$ points. Since $t\equiv 1\pmod r$, we have
\[
 |D\cap(T_F+v)|\equiv(t-1)(r-1)\equiv0\pmod r.
\]
Now take $v\in T_E\setminus E$ and count incidences with $D-v\subseteq A$.
Of the $r$ tangents through $v$, one is $T_E$. Thus
\[
 |D\cap(D-v)|\equiv\sum_{F\ne E}|D\cap(T_F+v)|\equiv r-1\pmod r,
\]
since the summand is one when $v\in T_F$ and a multiple of $r$ otherwise.
Each element of $T_E\setminus E$ therefore has multiplicity at least $r-1$.
The average is $t(t-1)/(st-s)=r-1$, so equality holds throughout.
Translation preserves these differences.
\end{proof}

\subsection*{Proof of Theorem A}
Recall that $A$ is a nonzero coset of $T_E$.
Fix $F\ne E$ and take the unique point of $D\cap T_F$ as origin in $A$.
Since $V=E\oplus T_F$, we have $T_E=E\oplus(T_E\cap T_F)$.
The cosets of $T_E\cap T_F$ in $A$ are precisely the intersections
of $A$ with cosets of $T_F$. The zero coset meets $D$ once and, by
Proposition~\ref{prop:section}, all others meet $D$ in multiples of $r$
points. Lemma~\ref{lem:projection} now gives $t=s^2$, so $m=2n$. It also
shows that every nonzero coset of $T_F$ meets $D$ in exactly $s+1$ points. \hfill\qed

\begin{remark}
For $m=n$ and odd $q$, the tangent spaces form a pseudo-oval in the
dual space \cite[Theorem~25]{HT25}. Thus no three share a nonzero
vector. For each $E$, the other $s$ tangents cut $T_E\setminus E$ into
$s$ disjoint sets of size $s-1$. Hence each point outside the egg elements
lies on zero or two tangents. As $t$ is odd, the same argument gives a relative
$(s,s,s,1)$-difference set. 
\end{remark}

\subsection*{Acknowledgements:} This paper forms part of an Australian Research Council Discovery Project
DP260101499.

\end{document}